\documentclass[11pt]{article}
\usepackage[letterpaper,margin=1in]{geometry}
\usepackage[T1]{fontenc}
\usepackage{amsmath,amssymb}
\usepackage{tikz-cd}
\usetikzlibrary{arrows}

\usepackage[colorlinks,linkcolor=black!75!red,citecolor=blue,
  bookmarksopen=true,bookmarksnumbered=true]{hyperref}
\usepackage[amsmath,thmmarks]{ntheorem}
\usepackage{cleveref}

\theoremstyle{plain}
\newtheorem{lemma}{Lemma}[section]
\newtheorem{proposition}[lemma]{Proposition}
\newtheorem{corollary}[lemma]{Corollary}
\newtheorem{theorem}[lemma]{Theorem}

\theoremstyle{nonumberplain}
\newtheorem{theoremN}{Theorem}

\theoremstyle{plain}
\theorembodyfont{\upshape}
\theoremsymbol{\ensuremath{\blacklozenge}}
\newtheorem{definition}[lemma]{Definition}
\newtheorem{example}[lemma]{Example}

\theoremstyle{nonumberplain}
\theoremsymbol{\ensuremath{\blacksquare}}
\newtheorem{proof}{Proof}

\crefname{section}{Section}{Sections}
\crefname{subsection}{\S}{\S\S}
\Crefname{subsection}{\S}{\S\S}
\crefformat{subsection}{#2\S#1#3}
\Crefformat{subsection}{#2\S#1#3}
\crefformat{equation}{(#2#1#3)}
\Crefformat{equation}{(#2#1#3)}

\allowdisplaybreaks

\begin{document}

\baselineskip=15pt

\title{Nondegenerate morphisms\\ of topological graph $C^*$-algebras}
\author{
  Atul Gothe, John Quigg, and Mariusz Tobolski
}

\date{}

\newcommand{\Addresses}{{
  \footnotesize

  \textsc{Instytut Matematyczny Polskiej Akademii Nauk, ul. \'Sniadeckich 8, 00-656 Warszawa, Poland}\par\nopagebreak
  \textsc{Instytut Matematyki, Uniwersytet Warszawski, ul. Stefana Banacha 2, 02-097 Warszawa, Poland}\par\nopagebreak
  \textit{E-mail address}:
  \texttt{a.gothe@uw.edu.pl}

  \bigskip

  \textsc{School of Mathematical and Statistical Sciences, Arizona State University, Tempe, AZ 85284}\par\nopagebreak
  \textit{E-mail address}:
  \texttt{quigg@asu.edu}

  \bigskip

  \textsc{Instytut Matematyczny, Uniwersytet Wroc\l{}awski, pl. Grunwaldzki 2/4, 50-384 Wroc\l{}aw, Poland}\par\nopagebreak
  \textit{E-mail address}:
  \texttt{mariusz.tobolski@math.uni.wroc.pl}
}}

\maketitle

\begin{abstract}
We extend the notion of a factor map between topological graphs to include non-proper maps between vertex and edge spaces. Our notion covers the examples coming from free and proper group actions on topological graphs, homeomorphisms, and partial homeomorphisms. Then, we show that the constructions of the Toeplitz topological graph $C^*$-algebra and the topological graph $C^*$-algebra give rise to contravariant functors from topological graphs with factor maps and with regular factor maps, respectively, to the category of $C^*$-algebras and nondegenerate homomorphisms, generalizing a~result known in the case of proper factor maps.
\end{abstract}


\vspace{.5cm}



\section{Introduction}\label{sec:introduction}

In the theory of noncommutative topology, $q$-deformation provides a way to construct noncommutative $C^*$-algebras 
that play the role of algebras of continuous functions on deformations of classical spaces 
(see~\cite{neshveyevtuset2012}). The Gelfand--Naimark duality~\cite{gelfandnaimark} gives a way
to express geometric features in terms of these algebras. For example, the inclusion $S^{2n-1}\hookrightarrow B^{2n}$ 
of a sphere as the boundary of a~ball induces a surjective $*$-homomorphism $C(B^{2n})\twoheadrightarrow C(S^{2n-1})$. 
Its $q$-deformed counterpart is the quotient map $C(B_q^{2n})\twoheadrightarrow C(S_\mu^{2n-1})$, where
$\mu^2=q$ in the conventions of Hong and Szyma\'nski~\cite{hongszymanskiballs}. Many noncommutative spaces, including
quantum spheres, even-dimensional quantum balls, and quantum lens spaces, admit graph $C^*$-algebraic
presentations~\cite{hongszymanski,hongszymanskiballs,brzezinskiszymanski}. 

In joint work with Hajac and Reznikoff~\cite{hrt20}, the third author showed that the passage from pushouts 
of spaces to pullbacks of function algebras via the Gelfand--Naimark duality 
has a counterpart for graph $C^*$-algebras. Here, gluing two graphs over a common subgraph yielded a pullback of the 
corresponding graph $C^*$-algebras. In~\cite{gqtgluing}, we extended this result to topological graphs. Hajac and the 
third author~\cite{th-24} determined conditions under which more general pushouts of directed graphs give rise to 
pullbacks of their algebras. In the present paper, we use $C^*$-correspondences to make the analogy with 
Gelfand--Naimark duality explicit. We start with Woronowicz's formulation of Gelfand--Naimark duality 
for locally compact Hausdorff spaces~\cite{woronowicz1}. If $X$ and $Y$ are locally compact Hausdorff spaces and 
$f:X\to Y$ is continuous, then pullback along $f$ induces a nondegenerate $*$-homomorphism
\[
f^*:C_0(Y)\longrightarrow C_b(X)\cong M(C_0(X)),
\qquad f^*(g):=g\circ f.
\]
Conversely, every nondegenerate $*$-homomorphism $C_0(Y)\to M(C_0(X))$ is induced in this way by a unique continuous
map $X\to Y$. We aim to find appropriate topological graph homomorphisms that would generalize the above equivalence 
for topological graph $C^*$-algebras.

Katsura introduced topological graphs in~\cite{katsura1}. They extend the 
concept of directed graphs by allowing locally compact Hausdorff vertex and edge spaces, with one of the incidence maps 
required to be a local homeomorphism. From the data of a topological graph $E$, one constructs a~$C^*$-correspondence  
and the topological graph $C^*$-algebra $C^*(E)$ is the Cuntz--Pimsner algebra of this correspondence~\cite{katsura1} 
(cf.~\cite{pimsner,katsura0}). This class includes graph $C^*$-algebras and crossed products by homeomorphisms. 
In~\cite{katsura2}, Katsura defined regular factor maps between topological 
graphs and showed that they contravariantly induce $*$-homomorphisms between the associated topological graph 
$C^*$-algebras. A related contravariant functoriality result for topological quivers was obtained 
in~\cite{tobolskiquivers}. The connection with Gelfand--Naimark duality appears at the level of the function algebras 
of the vertex spaces. Katsura defines factor maps using continuous maps between the one-point compactifications
that send $\infty$ to $\infty$, so precomposition induces a $*$-homomorphism between the algebras of functions 
vanishing at infinity on the vertex spaces. As in the setting above, allowing 
nonproper continuous maps leads naturally to $*$-homomorphisms into multiplier algebras. An instance of this already 
occurs for principal group actions on topological graphs. Deaconu, Kumjian, and the second author~\cite{dkq} 
used the (non-proper) projection onto the quotient graph to construct an embedding of its $C^*$-algebra into the 
multiplier algebra of the original graph $C^*$-algebra. In this paper, we generalize the notion of a factor map to 
allow nonproper continuous maps on the vertex and edge spaces, including the quotient projections arising from such 
actions.

A topological graph homomorphism $m$ between topological graphs $E$ and $F$ is a pair of continuous maps 
$m_0:E^0\to F^0$ and $m_1:E^1\to F^1$ intertwining the corresponding source and range maps. We define a factor map $m$ 
as a topological graph homomorphism for which the natural map
\[
E^1\longrightarrow F^1\times_{r_F,m_0}E^0,
\qquad e\longmapsto (m_1(e),r_E(e)),
\]
is a homeomorphism, and the analogous map
\[
E^1\longrightarrow F^1\times_{s_F,m_0}E^0,
\qquad e\longmapsto (m_1(e),s_E(e)),
\]
is proper. Here $X\times_{f,g}Y$ denotes a pullback of the maps $f:X\to Z$ and $g:X\to Z$. The following theorem summarizes the main consequences of our definition:
\begin{theoremN}
Every factor map $m:E\to F$ induces a nondegenerate gauge-equivariant $*$-ho\-mo\-mor\-phism
\[
\mathcal{T}C^*(F)\longrightarrow M(\mathcal{T}C^*(E)).
\]
If $m$ is regular, it also induces a nondegenerate gauge-equivariant $*$-homomorphism
\[
C^*(F)\longrightarrow M(C^*(E)).
\]
These assignments are contravariantly functorial. The induced homomorphisms are injective whenever $m_0(E^0)$ is dense in $F^0$.
\end{theoremN}
Here $\mathcal{T}C^*(E)$ is the Toeplitz--Pimsner algebra of the topological graph correspondence. The key tool in the proof is the notion of a Cuntz--Pimsner covariant morphism between $C^*$-correspondences which covariantly induces a nondegenerate $*$-homomorphism between the corresponding Cuntz--Pimsner algebras, as discussed by Kaliszewski, Robertson, and the second author in \cite{kqr}. 

In \Cref{sec:preliminaries}, we give a brief overview of the category of $G$-$C^*$-algebras and nondegenerate $G$-equivariant $*$-homomorphisms, Toeplitz--Pimsner and Cuntz--Pimsner algebras, and topological graphs. In \Cref{mortopgraph}, we introduce factor maps and establish their basic properties. In \Cref{sec:functoriality}, we recall the correspondence morphisms of~\cite{kqr}, establish functoriality for Toeplitz--Pimsner algebras, and prove the contravariant functoriality results for topological graph $C^*$-algebras.

\subsubsection*{Acknowledgements}
This work is part of the international project 
``Graph Algebras'' supported by EU framework HORIZON-MSCA-2021-SE-01, grant number
101086394. The international project was also co-financed by the Polish Ministry
of Science and Higher Education through the grant W24/HE/2023 (M.~Tobolski). 
A. Gothe and M. Tobolski would like to thank the Arizona State University for the excellent working conditions and great hospitality.

\subsubsection*{AI statement} The research direction, constructions, theorems, proofs, and original mathematical ideas 
are the authors' own. The authors used ChatGPT (Sol and Astra) as an auxiliary tool during the preparation of this 
manuscript, primarily for identifying relevant literature, checking technical arguments and calculations, and 
improving the exposition.

\section{Preliminaries}\label{sec:preliminaries}

\subsection{Nondegenerate homomorphisms and group actions}

Let $A$ and $B$ be $C^*$-algebras. A {\em nondegenerate $*$-homomorphism} from $A$ to $B$ is a $*$-homomorphism $\phi:A\to M(B)$ such that $\overline{\phi(A)B}=B$. Throughout the paper, we will use the following three categories.
\begin{align*}
{\bf C}_1^*&\text{: Unital $C^*$-algebras and unital $*$-homomorphisms}.\\
{\bf C}^*&\text{: $C^*$-algebras and $*$-homomorphisms}.\\
{\bf MC}^*&\text{: $C^*$-algebras and nondegenerate $*$-homomorphisms}.
\end{align*}
Note that ${\bf C}^*_1$ is a subcategory of both ${\bf C}^*$ and ${\bf MC}^*$. The category ${\bf MC}^*$ was successfully applied by Woronowicz in the study of locally compact quantum groups~\cite{woronowicz1,woronowicz2}. Furthermore, the subcategory of ${\bf MC}^*$ consisting of commutative $C^*$-algebras and nondegenerate $*$-homomorphisms is antiequivalent to the category of locally compact Hausdorff spaces and continuous maps, generalizing the Gelfand--Naimark duality~\cite[Lemma~1]{gelfandnaimark}. Note that the composition of arrows in the category ${\bf MC}^*$ is possible because nondegenerate $*$-homomorphisms uniquely extend to unital $*$-homomorphisms between multiplier algebras. For a nondegenerate $*$-homomorphism $\phi:A\to M(B)$, we denote this unique extension by $\overline{\phi}:M(A)\to M(B)$.

Let $G$ be a locally compact Hausdorff group. A {\em (strongly) continuous action} of $G$ on a $C^*$-algebra $A$ is a group homomorphism $\alpha:G\to{\rm Aut}(A)$ such that $(a,g)\mapsto \alpha_g(a)$ is continuous. A $C^*$-algebra equipped with a $G$-action is called a {\em $G$-$C^*$-algebra}. Since $\alpha_g$ is an automorphism for every $g\in G$, it extends to a strictly continuous action $\overline{\alpha}:G\to {\rm Aut}(M(A))$ given by the formulas
\[
\overline{\alpha_g}(x)\alpha_g(a)=\alpha_g(xa)\qquad\text{and}\qquad
\alpha_g(a)\overline{\alpha_g}(x)=\alpha_g(ax)\qquad\text{for all $g\in G$, $x\in M(A)$, and $a\in A$}.
\]
A nondegenerate $*$-homomorphism $\varphi:A\to M(B)$ between $G$-$C^*$-algebras with actions $\alpha$ and $\beta$, respectively, is a {nondegenerate $G$-homomorphism} (or is {\em $G$-equivariant}) if
\[
\varphi\circ\alpha_g=\overline{\beta_g}\circ\varphi,\qquad g\in G.
\]
Thus, we obtain a category:
\[
{\bf MC}^*_G:\text{$G$-$C^*$-algebras and nondegenerate $G$-homomorphisms}.
\]
Given an action $\alpha:G\to {\rm Aut}(A)$, we will often refer to the {\em (universal) crossed product $C^*$-algebra} $A\rtimes_\alpha G$~as introduced in~\cite{dkr66} (cf.~\cite{williams}).

\subsection{Toeplitz--Pimsner and Cuntz--Pimsner algebras}

General theory of Hilbert modules and $C^*$-correspondences can be found in~\cite{enchilada}. The pioneering idea of associating $C^*$-algebras to $C^*$-correspondences is due to Pimsner~\cite{pimsner}. Here we follow~\cite{katsura0}.

A {\em $C^*$-correspondence} over a $C^*$-algebra $A$ is a (right) Hilbert $A$-module $X$ together with a~left action implemented by a $*$-homomorphism $\varphi:A\to \mathcal{L}(X)$, where $\mathcal{L}(X)$ is the $C^*$-algebra of adjointable operators on $X$. We write $a\cdot \xi$ to denote $\varphi(a)(\xi)$ for all $a\in A$ and $\xi\in X$. A $C^*$-correspondence $X$ over $A$ is {\em nondegenerate} if $\overline{\rm span}(A\cdot X)=X$. Set $\mathcal{K}(X)=\overline{\rm span}\{\theta_{\xi,\eta}~:~\xi,\eta\in X\}$, where
\[
\theta_{\xi,\eta}(\zeta)=\xi\cdot\langle\eta,\zeta\rangle,\qquad \zeta\in X.
\]
Then $\mathcal{K}(X)$ is a closed ideal of $\mathcal{L}(X)$ and elements of $\mathcal{K}(X)$ are called {\em compact operators on $X$}.

\begin{definition}[{{\cite[Definition~2.1]{katsura0}}}]\label{correp}
A~{\em representation} of a $C^*$-correspondence $X$ over $A$ on a $C^*$-algebra $B$ is a pair $(\psi,\pi)$ consisting of a linear map $\psi:X\to B$ and a $*$-homomorphism $\pi:A\to B$ satisfying
\begin{enumerate}
\item[(R1)] $\psi(a\cdot \xi)=\pi(a)\psi(\xi)$ for all $a\in A$ and $\xi\in X$.
\item[(R2)] $\pi(\langle\xi,\eta\rangle)=\psi(\xi)^*\psi(\eta)$ for all $\xi,\eta\in X$.
\end{enumerate}
\end{definition}
A representation $(\psi,\pi)$ is {\em nondegenerate} if $\overline{\rm span}(\pi(A)B)=B=\overline{\rm span}(\psi(X)B)$ and {\em injective} if $\pi$ is injective.

\begin{definition}[{{\cite[Definition~3.1]{katsura0}}}, cf.~{{\cite{pimsner,fr99}}}]
The {\em Toeplitz--Pimsner algebra} $\mathcal{T}_X$ associated to a $C^*$-cor\-re\-spon\-dence $X$ over $A$ is the $C^*$-algebra $C^*(t^1_X,t^0_A)$ generated by the universal representation $(t^1_X,t^0_A)$ of $X$.
\end{definition}
By universality, for every representation $(\psi,\pi)$ of $X$ on a $C^*$-algebra $B$, we have a~$*$-homomorphism $\mathcal{T}_{\psi,\pi}:\mathcal{T}_X\to B$ onto $C^*(\psi,\pi)$ such that $\mathcal{T}_{\psi,\pi}\circ t^1_X=\psi$ and $\mathcal{T}_{\psi,\pi}\circ t^0_A=\pi$. The universal representation $(t_X^1,t_A^0)$ may be degenerate, as the
following example shows.

\begin{example}[cf.~{\cite[Example~A.1]{dkq}}]
If $E$ is the graph with two vertices $v$ and $w$
and one edge $e$ from $v$ to $w$, then we have that
$A_E=\mathbb{C}^2$ and $X_E=\mathbb{C}\delta_{e}$, where
$\delta_{e}$ is the characteristic function of the one-point
set~$\{e\}$. Furthermore,
$\mathcal{T}C^*(E)\cong M_2(\mathbb{C})\oplus\mathbb{C}$ and using
this isomorphism, we have that
\[
t^1_E(\delta_{e})=\left(\begin{bmatrix}0 & 1\\ 0 & 0\end{bmatrix},0\right).
\]
It is evident that $t^1_E$ is degenerate
\end{example}
Again, by universality, the formulas
\begin{equation}\label{toegauge}
\alpha_z(t^0_A(a))=t^0_A(a),\qquad \alpha_z(t^1_X(\xi))=zt^1_X(\xi),\qquad z\in\mathbb{T},\quad a\in A,\quad \xi\in X,
\end{equation}
give rise to a circle action $\alpha:\mathbb{T}\to{\rm Aut}(\mathcal{T}_X)$ on the Toeplitz--Pimsner algebra of a $C^*$-correspondence $X$ over $A$, called the~{\em gauge action}.

For a $C^*$-correspondence $X$ over $A$, we define an ideal
\[
J_X=\{a\in A~:~\varphi(a)\in\mathcal{K}(X)\text{ and }ab=0\text{ for all $b\in\ker\varphi$}\}
\]
of $A$. For every representation $(\psi,\pi)$ of $X$ on $B$, we define a $*$-homomorphism $\psi^{(1)}:\mathcal{K}(X)\to B$ by the formula
\begin{equation}\label{(1)map}
\psi^{(1)}(\theta_{\xi,\eta})=\psi(\xi)\psi(\eta)^*.
\end{equation}
for all $\xi,\eta\in X$.

\begin{definition}[{{\cite[Definition~3.4]{katsura0}}}]
A representation $(\psi,\pi)$ is {\em covariant} if $\pi(a)=\psi^{(1)}(\varphi(a))$ for all $a\in J_X$.
\end{definition}

\begin{definition}[{{\cite[Definition~3.5]{katsura0}}}, cf.~{{\cite{pimsner}}}]
The {\em Cuntz--Pimsner algebra}~$\mathcal{O}_X$ of a $C^*$-cor\-re\-spon\-dence $X$ over $A$ is the $C^*$-algebra $C^*(c^1_X,c^0_A)$ generated by the universal covariant representation $(c^1_X,c^0_A)$ of $X$.
\end{definition}
By universality, for every covariant representation $(\psi,\pi)$ of $X$ on $B$, there is a~$*$-ho\-mo\-mor\-phism $\mathcal{O}_{\psi,\pi}:\mathcal{O}_X\to B$ onto $C^*(\psi,\pi)$ such that $\mathcal{O}_{\psi,\pi}\circ c^1_X=\psi$ and $\mathcal{O}_{\psi,\pi}\circ c^0_A=\pi$. Since every covariant representation is a representation, there is a~surjective $*$-homomorphism $q:\mathcal{T}_X\to\mathcal{O}_X$, which we will refer to as the {\em canonical surjection}. Furthermore, the formulas
\begin{equation}\label{cuntzgauge}
\alpha_z(c^0_A(a))=c^0_A(a),\qquad \alpha_z(c^1_X(\xi))=zc^1_X(\xi),\qquad z\in\mathbb{T},\quad a\in A,\quad \xi\in X,
\end{equation}
give rise to a circle action $\alpha:\mathbb{T}\to{\rm Aut}(\mathcal{O}_X)$ on the Cuntz--Pimsner algebra of a $C^*$-correspondence $X$ over $A$, called the~{\em gauge action}. Note that the canonical surjection $q:\mathcal{T}_X\to \mathcal{O}_X$ is gauge equivariant, i.e. it intertwines the respective gauge actions.

From now on, all $C^*$-correspondences are assumed to be nondegenerate. The {\em multiplier correspondence} $M(X)$ of $X$ is the Banach space $\mathcal{L}(A,X)$ of adjointable operators from $A$ to $X$ (where on $A$ we consider the natural $C^*$-cor\-re\-spon\-dence structure) together with the natural left action by $M(A)$ and the right action and inner product $\langle x, y\rangle=x^*y$ given by the composition of operators.

\begin{definition}[{{\cite[Section~2]{kqr}, cf.~\cite[Definition~2.3]{katsura01}}}]\label{cormor}
Let $X$ and $Y$ be two $C^*$-cor\-re\-spon\-dences over $A$ and $B$, respectively. A pair $(\psi,\pi)$ consisting of a linear map $\psi:X\to M(Y)$ and a~$*$-homomorphism $\pi:A\to M(B)$ is a~{\em correspondence morphism} from $X$ to $Y$ if
\begin{enumerate}
\item[(M1)] $\psi(a\cdot\xi)=\pi(a)\cdot\psi(\xi)$ for all $a\in A$ and $\xi\in X$.
\item[(M2)] $\pi(\langle\xi,\eta\rangle)=\langle\psi(\xi),\psi(\eta)\rangle$ for all $\xi,\eta\in X$.
\end{enumerate}
Such a pair $(\psi,\pi)$ is {\em proper} if $\psi(X)\subseteq Y$ and $\pi(A)\subseteq B$ and {\em nondegenerate} if $\pi$ is nondegenerate and $\overline{\rm span}(\psi(X)\cdot B)=Y$.
\end{definition}
Note that a (nondegenerate) representation of a $C^*$-correspondence $X$ on $B$ is a (nondegenerate) correspondence homomorphism from $X$ to $B$ viewed as a correspondence over itself in a standard way. By~\cite[Lemma~2.6]{katsura01}, we obtain the following category:
\[
{\bf Corr}^*:\text{ Nondegenerate $C^*$-correspondences and proper correspondence morphisms}.
\]
The category ${\bf C}^*$ is a subcategory of ${\bf Corr}^*$.

\subsection{Topological graphs}

We refer the reader to~\cite{katsura1,katsura2,katsura3} for an extensive study of topological graphs and their $C^*$-algebras (with the source and range maps interchanged). A {\em topological graph} $E$ is a~quadruple $(E^0,E^1,s_E,r_E)$, where $E^0$ and $E^1$ are locally compact Hausdorff spaces and $s_E,r_E:E^1\to E^0$ are continuous maps such that $r_E$ is a local homeomorphism. We call $E^0$ the {\em vertex space}, $E^1$ the {\em edge space}, and $s_E$ and $r_E$ the {\em source} and the {\em range} map, respectively. We define the following subsets of $E^0$:
\begin{align*}
E_{\rm sink}^0&=E^0\setminus \overline{s_E(E^1)},\\
E_{\rm fin}^0&=\{v\in E^0~:~\text{there is a neighborhood $V$ of $v$ such that $s_E^{-1}(V)$ is compact}\},\\
E_{\rm reg}^0&=E^0_{\rm fin}\setminus \overline{E^0_{\rm sink}},\qquad E_{\rm sg}^0=E^0\setminus E^0_{\rm reg}.
\end{align*}
The elements of $E_{\rm sink}^0$ are called {\em sinks}, the elements of $E_{\rm reg}^0$ are called {\em regular}, and those of $E^0_{\rm sg}$ are called {\em singular}. We say that a topological graph $E$ is {\em row-finite} if $s_E(E^1)=E^0_{\rm reg}$.

Let $A_E=C_0(E^0)$ and let $X_E$ denote the linear space $C_c(E^1)$ completed with respect to the norm coming from the $A_E$-valued scalar product
\[
\langle \xi,\eta\rangle(v)=\sum_{r_E(e)=v}\overline{\xi(e)}\eta(e).
\]
Then $(X_E,A_E)$ is a $C^*$-correspondence with multiplications
\[
(\xi\cdot f)(e)=\xi(e)f(r_E(e)),\qquad (f\cdot\xi)(e)=f(s_E(e))\xi(e).
\]
Furthermore, it is shown in~\cite{katsura1} that
\[
X_E=\left\{\varphi\in C(E^1)~:~\text{\rm the function }v\longmapsto \sum_{r_E(e)=v}|\varphi(e)|^2\text{\rm~is in }C_0(E^0)\right\},
\]
where $C(E^1)$ denotes the space of continuous complex-valued functions on $E^1$.
The {\em $C^*$-algebra $C^*(E)$ of a topological graph $E$} is the Cuntz--Pimsner algebra of the $C^*$-cor\-re\-spon\-dence $X_E$ over $A_E$~\cite[Section~2]{katsura1}. Similarly, the Toeplitz topological graph $C^*$-algebra is
$\mathcal{T}C^*(E)=\mathcal{T}_{X_E}$.

\begin{example}\label{homeo}
Let $X$ be a locally compact Hausdorff space and let $\sigma:X\to X$ be a~homeomorphism. Consider the topological graph
\[
E^0=E^1=X,\qquad r_E={\rm id}_X,\qquad s_E=\sigma.
\]
Then $C^*(E)$ is isomorphic to the crossed product 
$C_0(X)\rtimes_\sigma\mathbb{Z}$~\cite[Example~2]{katsura1}. In particular, for $X=\mathbb{T}$ and $\sigma(z)=e^{2\pi\theta i}z$ for some irrational $\theta\in[0,1]$, we obtain the irrational rotation $C^*$-algebra $C(\mathbb{T})\rtimes_\theta\mathbb{Z}$.
\end{example}

\begin{example}\label{partial}
Let $X$ be a locally compact Hausdorff space. A {\em partial homeomorphism} is a homeomorphism $\sigma:U\to V$, where $U$ and $V$ are open subsets of $X$. Consider the topological graph
\[
E^0=X,\qquad E^1=U,\qquad r_E:U\hookrightarrow X,\qquad s_E=\sigma.
\]
Let $\theta:C_0(U)\to C_0(V)$ be a $*$-homomorphism defined by $\theta(f)=f\circ\sigma^{-1}$. By~\cite[Proposition~10.5]{katsura2}, $C^*(E)$ is isomorphic to the partial crossed product 
$C_0(X)\rtimes_{\theta}\mathbb{Z}$ of Exel~\cite[Definition~3.7]{exel}.
\end{example}

In~\Cref{mortopgraph}, we generalize the notion of a factor map between topological graphs due to 
Katsura~\cite[Definition~2.1]{katsura2}. Here we use the term {\em proper factor map} for the case in which
vertices are sent to vertices and edges to edges. We formulate the
definition directly on the vertex and edge spaces.

\begin{definition}\label{factorkatsura}
A {\em proper factor map} $m=(m_0,m_1)$ between topological graphs $E$ and $F$ is a pair of proper continuous maps
$m_0:E^0\to F^0$ and $m_1:E^1\to F^1$ such that
\begin{enumerate}
\item[(i)] For every $e\in E^1$, we have $s_F(m_1(e))=m_0(s_E(e))$ and $r_F(m_1(e))=m_0(r_E(e))$.
\item[(ii)] If $x\in F^1$ and $v\in E^0$ satisfy $r_F(x)=m_0(v)$, then there exists a unique element $e\in E^1$ such 
that $m_1(e)=x$ and $r_E(e)=v$.
\end{enumerate}
\end{definition}

\begin{definition}
A proper factor map $m:E\to F$ is {\em regular} if for every $v$ in $E^0$ such that $m_0(v)$ is in $ F^0_{\rm reg}$ the 
set $s_E^{-1}(v)$ is nonempty.
\end{definition}
By~\cite[Propositions~2.4 and~2.10]{katsura2}, we obtain two categories:
\begin{align*}
{\bf TGraph}_{\rm p}&:\text{ Topological graphs and proper factor maps}.\\
{\bf TGraph}_{\rm p,r}&:\text{ Topological graphs and proper regular factor maps}.
\end{align*}
Given a proper factor map $m:E\to F$, we can define the following maps
\begin{equation}\label{precomp}
\mu_0:A_F\to A_E,\qquad (\mu_0(f))(v)=f(m_0(v)),\qquad
\mu_1:X_F\to X_E,\qquad (\mu_1(\xi))(e)=\xi(m_1(e)).
\end{equation}

\begin{proposition}[{{\cite[Lemma~2.2]{katsura2}}}]\label{functprop}
The assignments
\begin{align*}
{\rm ob}({\bf TGraph}_{\rm p})\ni E&\longmapsto (X_E,A_E)\in{\rm ob}({\bf Corr}^*),\\
{\rm hom}({\bf TGraph}_{\rm p})\ni (m_0,m_1)&\longmapsto (\mu_1,\mu_0)\in{\rm hom}({\bf Corr}^*),
\end{align*}
where $(\mu_1,\mu_0)$ are given by~\Cref{precomp}, give rise to a contravariant functor from the category of topological graphs and proper factor maps to the category of $C^*$-correspondences and proper correspondence morphisms.
\end{proposition}

\section{Factor maps of topological graphs}\label{mortopgraph}

The notion of a graph homomorphism can be generalized to topological graphs almost verbatim.
\begin{definition}
A {\em topological graph homomorphism} $m=(m_0,m_1)$ between topological graphs $E$ and $F$ consists of continuous maps $m_0:E^0\to F^0$ and $m_1:E^1\to F^1$ making the diagrams
\begin{equation}\label{srdiag}
\begin{tikzcd}
E^1 \arrow[r,"r_E"] \arrow[d,"m_1"'] & E^0\arrow[d,"m_0"]\\
F^1 \arrow[r,"r_F"] & F^0
\end{tikzcd}
\qquad\text{and}\qquad
\begin{tikzcd}
E^1 \arrow[r,"s_E"] \arrow[d,"m_1"'] & E^0\arrow[d,"m_0"]\\
F^1 \arrow[r,"s_F"] & F^0
\end{tikzcd}
\end{equation}
commute.
\end{definition}
Let $(m_0,m_1)$ be a topological graph homomorphism from $E$ to $F$. Furthermore, let $F^1\times_{r_F,\,m_0}E^0$ and $F^1\times_{s_F,\,m_0}E^0$ denote the pullbacks (in the category of topological spaces and continuous maps) of the pairs $(r_F,\,m_0)$ and $(s_F,\,m_0)$, respectively. By the commutativity of the diagrams~\Cref{srdiag}, we obtain continuous maps
\begin{align}
\theta_r&:E^1\longrightarrow F^1\times_{r_F,\,m_0}E^0,\qquad e\longmapsto (m_1(e),r_E(e)), \label{rpull}\\
\theta_s&:E^1\longrightarrow F^1\times_{s_F,\,m_0}E^0,\qquad e\longmapsto (m_1(e),s_E(e)). \label{spull}
\end{align}

\subsection{Factor maps}

Recall that a continuous map $f:X\to Y$ between locally compact Hausdorff spaces is {\em proper} if $f^{-1}(K)$ is compact for every compact $K\subseteq Y$.

\begin{definition}\label{factormap}
Let $m:E\to F$ be a topological graph homomorphism. We say that $m$ is a {\em factor map} if $\theta_r:E^1\to F^1\times_{r_F,\,m_0}E^0$ given by~\Cref{rpull} is a homeomorphism and $\theta_s:E^1\to F^1\times_{s_F\,,m_0}E^0$ given by~\Cref{spull} is proper.
\end{definition}

\begin{proposition}\label{katandus}
Let $m:E\to F$ be a proper factor map in the sense of~\Cref{factorkatsura}. Then $m$ is a factor map in the sense of~\Cref{factormap}.
\end{proposition}
\begin{proof}
The condition (i) of~\Cref{factorkatsura} implies that $m$ is a topological graph homomorphism. Next, we claim that properness of $m_1$ implies properness of the continuous map $\theta_r$ given by the formula~\Cref{rpull}. Indeed, observe that $F^1\times_{r_F,\,,m_0}E^0$ is a closed subset of $F^1\times E^0$. Hence, compact subsets in $F^1\times_{r_F,\,,m_0}E^0$ are of the form $F^1\times_{r_F,\,,m_0}E^0\cap Q$, where $Q$ is compact in $F^1\times E^0$. Now, pick any compact subsets $K\subseteq F^1$ and $L\subseteq E^0$. We obtain that
\[
\theta_r^{-1}((K\times L)\cap F^1\times_{r_F,\,,m_0}E^0)=m_1^{-1}(K)\cap r_E^{-1}(L),
\]
which is compact by properness of $m_1$. Since for every compact set $Q\subseteq F^1\times E^0$, there exist compact sets $K\subseteq F^1$ and $L\subseteq E^0$ such that $Q\subseteq K\times L$ is closed, we conclude that $\theta_r$ is proper. Much in the same way, one proves that $\theta_s$ given by the formula~\Cref{spull} is proper. Finally, the condition (ii) of~\Cref{factorkatsura} implies that $\theta_r$ is bijective. Since every injective continuous proper map is closed, we conclude that $\theta_r$ is a homeomorphism.
\end{proof}
Using the reasoning analogous to that in the above proof, we obtain the following result.
\begin{proposition}\label{srproper}
Let $E$ be a topological graph with proper $r_E$ and $s_E$. If $m=(m_0,m_1)$ is a~topological graph homomorphism satisfying the condition~(ii) of~\Cref{factorkatsura}, then $m$ is a factor map.
\end{proposition}

Katsura proved that topological graphs together with proper factor maps form a category. The same is true for more general factor maps.
\begin{proposition}\label{category}
Topological graphs and factor maps form a category, denoted by~{\bf TGraph}.
\end{proposition}
\begin{proof}
Let {\rm ob}({\bf TGraph}) be the class of all topological graphs and let {\rm hom}({\bf TGraph}) be the class of factor maps. Given a topological graph $E$, let ${\rm id}_{E^0}:E^0\to E^0$ and ${\rm id}_{E^1}:E^1\to E^1$ denote the identity maps. Then, it is clear that $({\rm id}_{E^0},{\rm id}_{E^1})$ is the identity morphism in {\bf TGraph}. Since composition of continuous maps is clearly associative, it suffices to prove that $n\circ m$ is a factor map whenever $m$ and $n$ are. Since $n:F\to G$ and $m:E\to F$ are topological graph homomorphisms, $n\circ m$ is also a topological graph homomorphism, so that we have the following commutative diagram
\begin{equation}\label{compdiag}
\begin{tikzcd}
E^1\arrow[r,"m_1"]\arrow[d,"r_E"'] & F^1\arrow[r,"n_1"]\arrow[d,"r_F"] & G^1\arrow[d,"r_G"]\\
E^0\arrow[r,"m_0"] & F^0\arrow[r,"n_0"] & G^0.
\end{tikzcd}
\end{equation}
Both $m$ and $n$ are factor maps, hence, the squares in~\Cref{compdiag} are pullback diagrams. A standard category theory result (see, e.g.~\cite[Proposition 11.10]{joyofcats})
implies that the outer rectangle is also a pullback, i.e. that the unique continuous map from $E^1$ to the pullback $G^1\times_{r_G,\,n_0\circ m_0}E^0$ is a homeomorphism. Next, take any compact subsets $K\subseteq G^1$ and $L\subseteq E^0$. Then, $m_0(L)$ is a compact subset of $F^0$. Properness of the unique map from $F^1$ to the pullback $G^1\times_{s_G,\,n_0}F^0$, implies that the set $n_1^{-1}(K)\cap s_F^{-1}(m_0(L))$ is compact. Finally, by properness of the unique map from $E^1$ to the pullback $F^1\times_{s_F,\,m_0}E^0$, the set
\begin{align*}
m_1^{-1}(n_1^{-1}(K))\cap s_E^{-1}(L)&=m_1^{-1}(n_1^{-1}(K))\cap s_E^{-1}(m_0^{-1}(m_0(L)))\cap s_E^{-1}(L)\\
&=m_1^{-1}(n_1^{-1}(K))\cap m_1^{-1}(s_F^{-1}(m_0(L)))\cap s_E^{-1}(L)\\
&=m_1^{-1}(n_1^{-1}(K)\cap s_F^{-1}(m_0(L)))\cap s_E^{-1}(L)
\end{align*}
is compact, which finishes the proof.
\end{proof}

In what follows, we need three lemmas.
\begin{lemma}\label{rangebijectivity}
If $m:E\to F$ is a factor map, then the map
\[
r_E^{-1}(v)\ni e \longmapsto m_1(e)\in r_F^{-1}(m_0(v))
\]
is bijective for every $v\in E^0$.
\end{lemma}
\begin{proof}
Follows from bijectivity of $\theta_r$.
\end{proof}

\begin{lemma}\label{usefulemma}
If $m:E\to F$ is a factor map, then the sets
\[
m_1^{-1}(K)\cap r_E^{-1}(L)\qquad\text{and}\qquad m_1^{-1}(K)\cap s_E^{-1}(L)
\]
are compact for any compact subsets $K\subseteq F^1$ and $L\subseteq E^0$.
\end{lemma}
\begin{proof}
Follows from properness of $\theta_r$ and $\theta_s$.
\end{proof}

\begin{lemma}\label{otherlemma}
Let $m:E\to F$ be a factor map and let $K\subseteq F^1$ be compact. Then there exists $n\geq 0$ such that
\[
|m_1^{-1}(K)\cap r_E^{-1}(v)|\leq n\qquad\text{for all $v\in E^0$}.
\]
\end{lemma}
\begin{proof}
Since $r_F$ is a local homeomorphism, the compact set $K$ is covered by finitely many open sets $U_1,\ldots,U_n$ on each of which $r_F$ is injective. Thus
\[
|K\cap r_F^{-1}(w)|\leq n
\qquad\text{for every }w\in F^0.
\]
By the range-bijectivity condition for a factor map,
\[
|m_1^{-1}(K)\cap r_E^{-1}(v)|
=|K\cap r_F^{-1}(m_0(v))|\leq n
\]
for every $v\in E^0$.
\end{proof}

Finally, we introduce a regularity condition on factor maps.
\begin{definition}
A factor map $m:E\to F$ is regular if $m_0^{-1}(F^0_{\rm reg})\subseteq E^0_{\rm reg}$.
\end{definition}
Note that a proper regular factor map defines a regular factor map
due to~\Cref{katandus} and~\cite[Lemma~2.7]{katsura2}. It is clear that we obtain a category
\[
{\bf TGraph}_{\rm reg}:\text{ Topological graphs and regular factor maps}.
\]

Let us present three classes of examples (two based on~\Cref{homeo} and~\Cref{partial}) of regular factor maps which need not be proper.
\begin{example}
Let $X$ and $Y$ be locally compact Hausdorff spaces equipped with homeomorphisms $\sigma:X\to X$ and $\tau:Y\to Y$. Clearly, both $\sigma$ and $\tau$ define an action of $\mathbb{Z}$ on $X$ and $Y$, respectively. As in~\Cref{homeo}, we form topological graphs
\[
E^0=E^1=X,\quad r_E={\rm id}_{X},\quad s_E=\sigma\quad\text{and}\quad
F^0=F^1=Y,\quad r_F={\rm id}_Y,\quad s_F=\tau.
\]
Next, let $f:X\to Y$ be a continuous map such that $\tau\circ f=f\circ\sigma$, i.e. let $f$ be $\mathbb{Z}$-equivariant. It follows from~\Cref{srproper} that $m=(f,f)$ is a factor map. Furthermore, since $E^0=E^0_{\rm reg}$ and $F^0=F^0_{\rm reg}$, $m$ is always regular. Finally, $m$ is a proper factor map if and only if $f$ is proper.
\end{example}

\begin{example}
Let $X$ and $Y$ be locally compact Hausdorff spaces equipped with partial homeomorphisms $\sigma:U_X\to V_X$ and $\tau:U_Y\to V_Y$, respectively. Let $\iota_X:U_X\hookrightarrow X$ and $\iota_Y:U_Y\hookrightarrow Y$ denote the inclusions. As in~\Cref{partial}, we form topological graphs
\[
E^0=X,\quad E^1=U_X,\quad r_E=\iota_X,\quad s_E=\sigma
\]
and
\[
F^0=Y,\quad F^1=U_Y,\quad r_F=\iota_Y,\quad s_F=\tau.
\]
Let $f:X\to Y$ be a continuous map such that
\[
f^{-1}(U_Y)=U_X,\qquad
f^{-1}(V_Y)=V_X,\qquad
f\circ\sigma=\tau\circ f|_{U_X}.
\]
Then $m=(f,f|_{U_X})$ is a topological graph homomorphism. Projection onto the second coordinate identifies the range and source pullbacks with $f^{-1}(U_Y)=U_X$ and $f^{-1}(V_Y)=V_X$, respectively. Under these identifications, $\theta_r$ is the identity on $U_X$ and $\theta_s$ is the homeomorphism $\sigma:U_X\to V_X$. Thus, $m$ is a factor map. Moreover, since $E^0_{\rm reg}=V_X$ and $F^0_{\rm reg}=V_Y$ by~\cite[Lemma~10.4]{katsura2}, the equality $f^{-1}(V_Y)=V_X$ implies that $m$ is regular. The factor map $m$ is proper if and only if $f$ is proper.
\end{example}

\begin{example}\label{groupactions}
We follow~\cite[Section~3]{dkq}. Let $E$ be a topological graph and let $G$ be a locally compact Hausdorff group acting freely and properly on $E^1$ and $E^0$ such that $r_E$ and $s_E$ are $G$-equivariant and that the orbit spaces are again locally compact Hausdorff (such actions give rise to principal $G$-bundles over the orbit space). We define a~topological graph
\[
F^0=E^0/G,\qquad F^1=E^1/G,\qquad r_F=\widetilde{r_E},\qquad s_F=\widetilde{s_E},
\]
where the range and source maps are the maps induced on the orbit spaces by equivariance of $r_E$ and $s_E$. Let $m=(m_0,m_1)$ consist of the canonical quotient maps $m_0:E^0\to E^0/G$ and $m_1:E^1\to E^1/G$. By general theory of principal bundles (see, e.g.~\cite[Lemma~3.3]{dkq}), equivariance of $r_E$ and $s_E$ implies the diagrams~\Cref{srdiag} are pullbacks. Hence, $m$ is a factor map. Note that in this case $m_0$ and $m_1$ are surjective but neither of the maps $m_1$, $m_0$, $r_E$, $s_E$ is required to be proper.

Let us prove that $m$ is regular. First, we take $w\in F^0_{\rm reg}$. Then there exists a neighborhood $W$ of $w$ such that $s_F^{-1}(W)$ is compact. Take any $v\in E^0$ such that $m_0(v)=w$. We need to prove that $v\in E^0_{\rm reg}$. Let $V$ be any compact neighborhood of $v$. Then $V\cap m_0^{-1}(W)$ is also a neighborhood of $v$. Since $m$ is a graph homomorphism, we obtain that
\[
s_E^{-1}(V\cap m_0^{-1}(W))=s_E^{-1}(V)\cap s_E^{-1}(m_0^{-1}(W))
=s_E^{-1}(V)\cap m_1^{-1}(s_F^{-1}(W)).
\]
Due to \Cref{usefulemma}, the above set is compact, so that $v\in E^0_{\rm fin}$. Finally, since $\theta_s$ is surjective, we have that $m_0^{-1}(F^0_{\rm reg})\subseteq s_E(E^1)$. Since $m_0^{-1}(F^0_{\rm reg})$ is open, it is disjoint from $\overline{E^0_{\rm sink}}$. Hence, $v\in E^0_{\rm reg}$ and we are done.
\end{example}

\section{Contravariant functoriality}\label{sec:functoriality}

\subsection{Relative multipliers and correspondence morphisms}

In this section, we consider more general correspondence morphisms. Let $A$ and $C$ be $C^*$-algebras and let $\kappa:C\to M(A)$ be a nondegenerate $*$-homomorphism. Following~\cite[Definition~A.3]{dkq} (cf.~\cite[$\S$~1.4]{enchilada}), we define the {\em relative multiplier algebra}
\[
M_C(A)=\{x\in M(A)~:~\kappa(C)x\cup x\kappa(C)\subseteq A\}.
\]
The $C$-strict topology on $M_C(A)$ is given by the seminorms
\[
x\longmapsto \|\kappa(c)x\|,\qquad x\longmapsto \|x\kappa(c)\|,\qquad c\in C.
\]
It is known that $M_C(A)$ is a $C^*$-subalgebra of $M(A)$ in which multiplication and involution are separately $C$-strictly continuous and that $M_C(A)$ is a $C$-strict completion of $A$~\cite[Lemma~A.4(2)(3)]{dkq}. Naturally, we have that $M_A(A)=M(A)$.

Let $X$ be a nondegenerate $C^*$-correspondence over~$A$. Since $M(X)$ is a $C^*$-correspondence over $M(A)$, by composing with $\overline{\kappa}$, we obtain an $M(C)$-bimodule structure on $M(X)$ (note that it might not be a correspondence).
In this case, the {\em relative multipliers}~\cite[Definition~A.8]{dkq} of $X$ are defined to be
\[
M_C(X)=\{x\in M(X)~:~\kappa(C)\cdot x\cup x\cdot\kappa(C)\subseteq X\}.
\]
The $C$-strict topology on $M_C(X)$ is given by the seminorms
\[
x\longmapsto \|\kappa(c)\cdot x\|,\qquad
x\longmapsto \|x\cdot\kappa(c)\|,\qquad x\in M_C(X),\quad c\in C.
\]
It is known that $M_C(X)$ is a $C^*$-correspondence over $M_C(A)$ (with all operations separately $C$-strictly continuous) and that $M_C(X)$ is a $C$-strict completion of $X$ (see~\cite[Lemma~A.9(2)(4)]{dkq}). Clearly, $M_C(A)$ gives an example of the above structure where we consider $A$ to be a correspondence over itself in the natural way.

\begin{definition}\label{deccorr}
Let $X$ and $Y$ be nondegenerate $C^*$-correspondences over $A$ and $B$, respectively. A pair $(\psi,\pi)$ consisting of a~linear map $\psi:X\to M(Y)$ and a $*$-homomorphism $\pi:A\to M(B)$ is a~{\em Toeplitz--Pimsner (TP) correspondence morphism} from $X$ to $Y$ if
\begin{enumerate}
\item[(T1)] $(\psi,\pi)$ is a correspondence morphism (see~\Cref{cormor}).
\item[(T2)] $\pi$ is nondegenerate.
\item[(T3)] $\psi(X)\subseteq M_B(Y)$.
\end{enumerate}
\end{definition}
Recall that not all TP correspondence morphisms are nondegenerate. Composing TP correspondence morphisms is well defined by~\cite[Proposition~A.11]{dkq}.
Thus, we obtain a category:
\[
{\bf Corr}^*_{\rm TP}:\text{ Nondegenerate $C^*$-correspondences and TP correspondence morphisms}.
\]

\subsection{Toeplitz--Pimsner functoriality}

The next lemma is crucial for proving functoriality of the Toeplitz--Pimsner construction.
\begin{lemma}\label{replem}
Let $(\psi,\pi):(X,A)\to (M(Y),M(B))$ be a TP correspondence morphism of nondegenerate correspondences. Then, $(\overline{t_Y^1}\circ\psi,\overline{t^0_B}\circ\pi)$ is a representation of the $C^*$-correspondence $X$ over $A$ on $M_B(\mathcal{T}_Y)$.
\end{lemma}
\begin{proof}
Let $(t_Y^1,t^0_B)$ be the universal representation of the $C^*$-correspondence $Y$ over $B$ on $\mathcal{T}_Y$. 
From~\cite[Corollary~A.14(1)]{dkq}, we obtain a representation $(\overline{t^1_Y},\overline{t^0_B})$ of the $C^*$-
correspondence $M_B(Y)$ over $M(B)$ on $M_B(\mathcal{T}_Y)$. The map $\overline{t^0_B}\circ\pi:A\to M(\mathcal{T}_Y)$ 
has image in $M_B(\mathcal{T}_Y)$ and is nondegenerate as a~composition of nondegenerate $*$-homomorphisms. Indeed, 
$t^0_B$ is nondegenerate by nondegeneracy of $Y$ and $\pi$ is nondegenerate by the condition (T2) of~\Cref{deccorr}. 
Next, consider the linear map $\overline{t^1_Y}\circ\psi$, which is well defined by the condition (T3) 
of~\Cref{deccorr}. The conditions (R1) and (R2) of~\Cref{correp} for 
$(\overline{t_Y^1}\circ\psi,\overline{t^0_B}\circ\pi)$ follow from the conditions (M1) and (M2) of~\Cref{cormor} for 
$(\overline{t^1_Y},\overline{t^0_B})$ and $(\psi,\pi)$.
\end{proof}

\begin{theorem}\label{toefunct}
The assignments
\begin{align*}
{\rm ob}({\bf Corr}^*_{\rm TP})\ni (X,A)&\longmapsto \mathcal{T}_X\in{\rm ob}({\bf MC}^*_\mathbb{T}),\\
{\rm hom}({\bf Corr}^*_{\rm TP})\ni (\psi,\pi)&\longmapsto \mathcal{T}_{\psi_Y,\pi_B}\in{\rm hom}({\bf MC}^*_{\mathbb{T}}),
\end{align*}
where $\psi_Y=\overline{t^1_Y}\circ\psi$ and $\pi_B=\overline{t^0_B}\circ\pi$, give rise to a covariant functor from the category of nondegenerate $C^*$-correspondences and TP correspondence morphisms to the category of $\mathbb{T}$-$C^*$-algebras and nondegenerate $\mathbb{T}$-ho\-mo\-mor\-phisms. Furthermore, $\mathcal{T}_{\psi_Y,\pi_B}$ is nondegenerate, and is injective whenever $\pi$ is.
\end{theorem}
\begin{proof}
Since we know from~\Cref{replem} that $(\psi_Y,\pi_B)=(\overline{t^1_Y}\circ\psi,\overline{t^0_B}\circ\pi)$ is a~representation of the $C^*$-correspondence $X$ over $A$, by universality, we obtain a $*$-homomorphism $\mathcal{T}_{\psi_Y,\pi_B}:\mathcal{T}_X\to M_B(\mathcal{T}_Y)$. We have to prove that $\mathcal{T}_{\psi_Y,\pi_B}$ is a nondegenerate $\mathbb{T}$-homomorphism. First, we consider the gauge actions $\alpha$ and $\beta$ on $\mathcal{T}_X$ and $\mathcal{T}_Y$, respectively. Since $\alpha_z$ fixes $t_A^0(A)$ pointwise, its extension preserves $M_A(\mathcal{T}_X)$ and is $A$-strictly continuous. Indeed, for every $x\in M_A(\mathcal{T}_X)$ and $a\in A$, we have
\[
\|\overline{\alpha_z}(x)t_A^0(a)\|=\|\alpha_z(xt_A^0(a))\|=\|xt_A^0(a)\|,
\]
and similarly for the seminorms $x\mapsto\|t_A^0(a)x\|$. Moreover, $\overline{t^0_A}:M(A)\to M_A(\mathcal{T}_X)$ is $A$-strictly continuous by~\cite[Corollary~A.14(1)]{dkq}. By completeness, for any $m\in M(A)$ there is a net $(a_\lambda)\subseteq A$ converging ($A$-)strictly to $m$. Thus, we have that
\[
\overline{\alpha_z}(\overline{t^0_A}(m))
=\overline{\alpha_z}(\overline{t^0_A}(\lim_\lambda a_\lambda))
=\lim_\lambda \alpha_z(t^0_A(a_\lambda))
=\lim_\lambda t^0_A(a_\lambda)
=\overline{t^0_A}(m).
\]
Similarly, $\overline{t^1_X}$ is $A$-strictly continuous by~\cite[Corollary~A.14(1)]{dkq} and, by density, for any $x\in M_A(X)$ there is a net $(\xi_\lambda)\subseteq X$ converging $A$-strictly to $x$. Therefore, we have that
\[
\overline{\alpha_z}(\overline{t^1_X}(x))
=\overline{\alpha_z}(\overline{t^1_X}(\lim_\lambda \xi_\lambda))
=\lim_\lambda \alpha_z(t^1_X(\xi_\lambda))
=\lim_\lambda zt^1_X(\xi_\lambda)
=z\overline{t^1_X}(x).
\]
The above considerations imply that
\[
\mathcal{T}_{\psi_Y,\pi_B}(\alpha_z(t_A^0(a)))
=\mathcal{T}_{\psi_Y,\pi_B}(t_A^0(a))
=\overline{t_B^0}(\pi(a))
=\overline{\beta_z}(\overline{t_B^0}(\pi(a)))
=\overline{\beta_z}(\mathcal{T}_{\psi_Y,\pi_B}(t_A^0(a))),
\]
\[
\mathcal{T}_{\psi_Y,\pi_B}(\alpha_z(t_X^1(\xi)))
=\mathcal{T}_{\psi_Y,\pi_B}(zt^1_X(\xi))
=z\overline{t_Y^1}(\psi(\xi))
=\overline{\beta_z}(\overline{t_Y^1}(\psi(\xi)))
=\overline{\beta_z}(\mathcal{T}_{\psi_Y,\pi_B}(t_X^1(\xi))),
\]
for all $z\in\mathbb{T}$, $a\in A$, and $\xi\in X$. Since $\mathcal{T}_X=C^*(t^1_X,t^0_A)$, we conclude that $\mathcal{T}_{\psi_Y,\pi_B}$ is a $\mathbb{T}$-homomorphism. Next, let us prove that $\mathcal{T}_{\psi_Y,\pi_B}$ is nondegenerate.
Take any $y\in\mathcal{T}_Y$. Since both $t^0_B$ and $\pi$ are nondegenerate, $y$ can be approximated by sums of elements of the form $\overline{t^0_B}(\pi(a))y'$, where $a\in A$ and $y'\in\mathcal{T}_Y$. Notice that
\[
\overline{t_B^0}(\pi(a))y'=\mathcal{T}_{\psi_Y,\pi_B}(t^0_A(a))y',\qquad a\in A,\quad y'\in\mathcal{T}_Y.
\]
Hence, $\mathcal{T}_{\psi_Y,\pi_B}$ is nondegenerate.

To prove functoriality, note that $\mathcal{T}_{({\rm id}_X)_X,({\rm id}_A)_A}=\mathcal{T}_{t^1_X,t^0_A}={\rm id}_{\mathcal{T}_X}$. Finally, let $(\phi,\mu):(Y,B)\to (M_C(Z),M(C))$ and $(\psi,\pi):(X,A)\to (M_B(Y),M(B))$. We claim that
\begin{equation}\label{functorialitytp}
\overline{\mathcal{T}_{\phi_Z,\mu_C}}\circ\mathcal{T}_{\psi_Y,\pi_B}
=\mathcal{T}_{(\overline{\phi}\circ\psi)_Z,(\overline{\mu}\circ\pi)_C}.
\end{equation}
Indeed, observe that
\[
\overline{\mathcal{T}_{\phi_Z,\mu_C}}(\mathcal{T}_{\psi_Y,\pi_B}(t^0_A(a)))
=\overline{\mathcal{T}_{\phi_Z,\mu_C}}(\overline{t^0_B}(\pi(a)))
=\overline{t^0_C}(\overline{\mu}(\pi(a)))
\]
and similarly
\[
\overline{\mathcal{T}_{\phi_Z,\mu_C}}(\mathcal{T}_{\psi_Y,\pi_B}(t^1_X(\xi)))
=\overline{\mathcal{T}_{\phi_Z,\mu_C}}(\overline{t^1_Y}(\psi(\xi)))
=\overline{t^1_Z}(\overline{\phi}(\psi(\xi))).
\]
By uniqueness of $\mathcal{T}_{(\overline{\phi}\circ\psi)_Z,(\overline{\mu}\circ\pi)_C}$, we get the equality~\Cref{functorialitytp}.

Finally, assume that $\pi$ is injective and that $\pi_B(a)\in\psi_Y^{(1)}(\mathcal K(X))$.
By condition (T3), for all $b,c\in B$, we have
\[
t_B^0(b\pi(a)c)
=t_B^0(b)\pi_B(a)t_B^0(c)
\in t_B^0(B)\cap
(t_Y^1)^{(1)}(\mathcal K(Y))=\{0\}.
\]
Injectivity of $t_B^0$ implies that $b\pi(a)c=0$ for all $b,c\in B$, so $\pi(a)=0$ and hence $a=0$.
Together with gauge equivariance, \cite[Theorem~6.2]{katsura0} now gives injectivity of $\mathcal T_{\psi_Y,\pi_B}$.
\end{proof}

\subsection{Cuntz--Pimsner functoriality}

For the purposes of the next definition, we introduce some notation. If $I$ is an ideal of a $C^*$-algebra $A$, we put
\[
M(A;I):=\{x\in M(A)~:~xA\cup Ax\subseteq I\}.
\]
To define an analog of a covariant representation for TP correspondence morphisms, we need the following notion.

\begin{definition}\label{cpmor}
Let $X$ and $Y$ be nondegenerate $C^*$-correspondences over $A$ and $B$, respectively. A pair $(\psi,\pi)$ consisting of a linear map $\psi:X\to M(Y)$ and a $*$-homomorphism $\pi:A\to M(B)$ is a {\em Cuntz--Pimsner (CP) covariant correspondence morphism} from $X$ to $Y$ if
\begin{enumerate}
\item[(C1)] $(\psi,\pi)$ is a TP correspondence morphism (see~\Cref{deccorr}).
\item[(C2)] $\pi(J_X)\subseteq M(B;J_Y)$.
\item[(C3)] The diagram
\[
\begin{tikzcd}
J_X \arrow[r,"\pi|"]\arrow[d,"\varphi_A|"'] & M(B;J_Y)\arrow[d,"\overline{\varphi_B}|"]\\
\mathcal{K}(X) \arrow[r,"\psi^{(1)}"] & M_B(\mathcal{K}(Y))
\end{tikzcd}
\]
commutes, where $\psi^{(1)}$ is the homomorphism provided by~\cite[Proposition~2.1]{kqr}.
\end{enumerate}
\end{definition}
By~\cite[Theorem~3.5]{kqr}, we obtain a category
\[
{\bf Corr}^*_{\rm CP}:\text{ Nondegenerate $C^*$-correspondences and CP correspondence morphisms}.
\]

Let us state the following result~\cite[Corollary~3.6]{kqr} and formulate its corollary.
\begin{theorem}\label{functor}
Let $(X,A)$ and $(Y,B)$ be nondegenerate $C^*$-correspondences and let $(\psi,\pi)$ be a Cuntz--Pimsner covariant correspondence homomorphism from $(X,A)$ to $(Y,B)$. Then there is a unique $*$-homomorphism $\mathcal{O}_{\psi_Y,\pi_B}$ making the diagram
\[
\begin{tikzcd}
(X,A) \arrow[r,"{(\psi,\pi)}"]\arrow[d,"{(c_X^1,c_A^0)}"'] & (M_B(Y),M(B))\arrow[d,"{(\,\overline{c^1_Y},\,\overline{c^0_B}\,)}"]\\
\mathcal{O}_X \arrow[r,"{\mathcal{O}_{\psi_Y,\pi_B}}"] & M_B(\mathcal{O}_Y)
\end{tikzcd}
\]
commute. Furthermore, $\mathcal{O}_{\psi_Y,\pi_B}$ is nondegenerate, and is injective whenever $\pi$ is.
\end{theorem}

\begin{corollary}\label{cuntzfunct}
The assignments
\begin{align*}
{\rm ob}({\bf Corr}^*_{\rm CP})\ni (X,A)&\longmapsto \mathcal{O}_X\in{\rm ob}({\bf MC}^*_\mathbb{T}),\\
{\rm hom}({\bf Corr}^*_{\rm CP})\ni (\psi,\pi)&\longmapsto \mathcal{O}_{\psi_Y,\pi_B}\in{\rm hom}({\bf MC}^*_{\mathbb{T}}),
\end{align*}
where $\psi_Y=\overline{c^1_Y}\circ\psi$ and $\pi_B=\overline{c^0_B}\circ\pi$, give rise to a covariant functor from the category of nondegenerate $C^*$-correspondences and CP correspondence morphisms to the category of $\mathbb{T}$-$C^*$-algebras and nondegenerate $\mathbb{T}$-ho\-mo\-mor\-phisms.
\end{corollary}


\subsection{Contravariant functoriality of C*-algebras of topological graphs}

Every proper factor map $m:E\to F$ induces a correspondence homomorphism $(X_F,A_F)\to (X_E,A_E)$ by~\cite[Lemma~2.2]{katsura2}. By considering potentially non-proper factor maps, we have to deal with nondegenerate correspondence homomorphisms into multiplier correspondences. If $m:E\to F$ is a factor map, we define the nondegenerate $*$-homomorphism
\begin{equation}\label{facalg}
A_F=C_0(F^0)\ni f\overset{\mu_0}{\longmapsto} f\circ m_0\in C_b(E^0)=M(A_E).
\end{equation}
Furthermore, for every $\xi\in C_c(F^1)$ and $f\in C_c(E^0)$, we define a function $\mu_1(\xi)\cdot f:E^1\to\mathbb{C}$ by
\begin{equation}\label{faccor}
(\mu_1(\xi)\cdot f)(e)=\xi(m_1(e))f(r(e)).
\end{equation}
Our proof of functoriality follows the appropriate parts of the proof of~\cite[Theorem~5.6]{dkq}, where the same results were proved for the class of topological graph morphisms~\Cref{groupactions}. The exposition is closer to~\cite[Section~2]{katsura2}, emphasizing the existence of a functor from {\bf TGraph} to {\bf MC$^*$}. We also provide functoriality for Toeplitz graph $C^*$-algebras which was absent in~\cite{dkq}.

We are ready to state the following two lemmas.
\begin{lemma}\label{linearmap}
Let $m:E\to F$ be a factor map. Then, the formula~\Cref{faccor} gives rise to a bounded linear map $\mu_1:X_F\to M_{A_E}(X_E)$.
\end{lemma}
\begin{proof}
For every $\xi\in C_c(F^1)$ and $f\in C_c(E^0)$, the function $\mu_1(\xi)\cdot f\in C_c(E^1)$ by~\Cref{usefulemma}. We have to prove that $\mu_1$ extends to a bounded linear map $X_F\to M_{A_E}(X_E)$. First, observe that
\begin{align*}
\langle\mu_1(\xi)\cdot f,\mu_1(\xi)\cdot f\rangle(v)
&=\sum_{r_E(e)=v}|\xi(m_1(e))|^2|f(r_E(e))|^2\\
&=|f(v)|^2\sum_{r_F(x)=m_0(v)}|\xi(x)|^2\\
&=\langle\xi,\xi\rangle(m_0(v))|f(v)|^2
\leq\|\xi\|^2\|f\|^2
\end{align*}
for all $v\in E^0$, where in the second equality we used~\Cref{rangebijectivity}. We infer that $\|\mu_1(\xi)\cdot f\|\leq \|\xi\|\|f\|$, which implies that the map $C_c(E^0)\ni f\mapsto\mu_1(\xi)\cdot f\in C_c(E^1)$ is bounded. Therefore, we obtain a~bounded map $\mu_1(\xi):A_E\to X_E$ for every $\xi\in C_c(F^1)$.

To show that $\mu_1(\xi)$ is adjointable, for every $\eta\in C_c(E^1)$, we consider the function $\mu_1(\xi)^*\cdot\eta:E^0\to\mathbb{C}$ given by the formula
\[
(\mu_1(\xi)^*\cdot\eta)(v)=\sum_{r_E(e)=v}\overline{\xi(m_1(e))}\eta(e).
\]
It is well defined due to~\Cref{usefulemma} and compactly supported by~\cite[Lemma~1.4]{katsura1}. To prove that $\mu_1(\xi)^*$ is bounded, we compute
\begin{align*}
|(\mu_1(\xi)^*\cdot\eta)(v)|^2
&\leq
\left(\sum_{r_E(e)=v}|\xi(m_1(e))|^2\right)
\left(\sum_{r_E(e)=v}|\eta(e)|^2\right)\\
&=\langle\xi,\xi\rangle(m_0(v))
  \langle\eta,\eta\rangle(v)
\leq\|\xi\|^2\|\eta\|^2.
\end{align*}
Here we used the Cauchy--Schwarz inequality and~\Cref{rangebijectivity}. We obtain a bounded linear map $\mu_1(\xi)^*:X_E\to A_E$. Our formula for $\mu_1(\xi)^*\cdot\eta$ was chosen so that
\begin{align*}
\langle\mu_1(\xi)\cdot f,\eta\rangle(v)&=\sum_{r_E(e)=v}\overline{(\mu_1(\xi)\cdot f)(e)}\eta(e)
=\sum_{r_E(e)=v}\overline{\xi(m_1(e))f(v)}\eta(e)\\
&=\overline{f(v)}\sum_{r_E(e)=v}\overline{\xi(m_1(e))}\eta(e)
=\overline{f(v)}(\mu_1(\xi)^*\cdot\eta)(v)
=\langle f,\mu_1(\xi)^*\cdot\eta\rangle(v)
\end{align*}
for all $f\in C_c(E^0)$, $\eta\in C_c(E^1)$, and $v\in E^0$. We conclude that $\mu_1(\xi)\in M(X_E)$ and by continuity we get a bounded linear map $\mu_1:X_F\to M(X_E)$.

It is left to prove that $\mu_1(X_F)\subseteq M_{A_E}(X_E)$. It suffices to show that $f\cdot\mu_1(\xi)\in C_c(E^1)$ for any $\xi\in C_c(F^1)$ and $f\in C_c(E^0)$. Pick a function $h\in C_c(E^0)$ and $e\in E^1$. Then, we have
\[
(f\cdot\mu_1(\xi)\cdot h)(e)=f(s(e))\xi(m_1(e))h(r(e)).
\]
We infer that $(f\cdot\mu_1(\xi))(e)=f(s(e))\xi(m_1(e))$, so that $f\cdot\mu_1(\xi)\in C_c(E^1)$ by~\Cref{usefulemma}.
\end{proof}
Note that in the above proof, properness of $\theta_s$ was used only to prove that $\mu_1(X_F)\subseteq M_{A_E}(X_E)$. Therefore, to obtain a bounded linear map from $X_F$ to $M(X_E)$ it suffices to assume that $m$ is a~topological graph homomorphism and that $\theta_r$ is a homeomorphism.

\begin{lemma}\label{corhom}
Let $m:E\to F$ be a factor map. Then, the formulas~\Cref{facalg} and~\Cref{faccor} give rise to a~TP~correspondence morphism $(X_F,A_F)\to (M_{A_E}(X_E),M(A_E))$.
\end{lemma}
\begin{proof}
First, by \Cref{linearmap}, $\mu_1$ is a bounded linear map from $X_F$ to $M_{A_E}(X_E)$ so that the condition (T3) of \Cref{deccorr} is satisfied. It is also clear that $\mu_0:A_F\to M(A_E)$ is a nondegenerate $*$-homomorphism, which implies the condition (T2) of \Cref{deccorr}. It remains to prove the condition (T1) of \Cref{deccorr} or, equivalently, the conditions (M1) and (M2) of~\Cref{cormor}. The condition (M1) follows from the computation:
\begin{align*}
(\mu_1(f\cdot\xi)\cdot h)(e)&=(f\cdot\xi)(m_1(e))h(r(e))
=f(s_F(m_1(e)))\xi(m_1(e))h(r_E(e))\\
&=f(m_0(s_E(e)))(\mu_1(\xi)\cdot h)(e)
=((\mu_0(f)\cdot\mu_1(\xi))\cdot h)(e)
\end{align*}
for all $f\in C_c(F^0)$, $\xi\in C_c(F^1)$, $h\in C_c(E^0)$, and $e\in E^1$. Here we used the fact that $m$ is a~topological graph homomorphism.

To prove the condition (M2), note that for all $\xi, \eta\in C_c(F^1)$, $f\in C_c(E^0)$, and $v\in E^0$, we have
\begin{align*}
(\langle\mu_1(\xi),\mu_1(\eta)\rangle f)(v)
&=(\mu_1(\xi)^*\cdot\mu_1(\eta)\cdot f)(v)
=\sum_{r_E(e)=v}\overline{\xi(m_1(e))}(\mu_1(\eta)\cdot f)(e)\\
&=\sum_{r_E(e)=v}\overline{\xi(m_1(e))}\eta(m_1(e))f(v)
=\langle\xi,\eta\rangle(m_0(v))f(v)\\
&=(\mu_0(\langle\xi,\eta\rangle)f)(v).
\end{align*}
Here again we used~\Cref{rangebijectivity} to get the fourth equality.
\end{proof}

\begin{lemma}\label{funtpcorr}
The assignments
\begin{align*}
{\rm ob}({\bf TGraph})\ni E&\longmapsto (X_E,A_E)\in{\rm ob}({\bf Corr^*}_{\rm TP}),\\
{\rm hom}({\bf TGraph})\ni (m_0,m_1)&\longmapsto(\mu_1,\mu_0)\in{\rm hom}({\bf Corr^*}_{\rm TP}),
\end{align*}
give rise to a contravariant functor from the category of topological graphs and factor maps to the category of nondegenerate correspondences and TP correspondence morphisms.
\end{lemma}
\begin{proof}
First, $(X_E,A_E)$ is a nondegenerate correspondence and $(\mu_1,\mu_0)$ is a TP correspondence morphism by \Cref{corhom}. Hence, the above assignments are well defined. Note that if $(m_0,m_1)=({\rm id}_{E^0},{\rm id}_{E^1})$, then clearly the formulas \Cref{facalg} and~\Cref{faccor} imply that $(\mu_1,\mu_0)=({\rm id}_{X_E},{\rm id}_{A_E})$. Let $(\mu_1,\mu_0)$, $(\nu^1,\nu^0)$, and $(\pi^1,\pi^0)$ denote the correspondence morphisms associated to $m$, $n$, and $p=n\circ m$, respectively. Then, using formula~\Cref{facalg}, we obtain that
\[
\pi^0(f)=f\circ p_0=f\circ n_0\circ m_0
=\overline{\mu_0}(f\circ n_0)
=\overline{\mu_0}(\nu^0(f)),
\qquad f\in C_0(G^0).
\]
Similarly, using formula~\Cref{faccor}, we obtain
\[
(\pi^1(\xi)\cdot(\mu_0(f_1)f_2))(e)
=\xi(n_1(m_1(e)))f_1(m_0(r_E(e)))f_2(r_E(e)),
\]
where $\xi\in C_c(G^1)$, $f_1\in C_c(F^0)$, $f_2\in C_c(E^0)$, and $e\in E^1$.
Next, we compute
\[
(\overline{\mu_1}(\nu^1(\xi))\cdot(\mu_0(f_1)f_2))(e)
=(\mu_1(\nu^1(\xi)\cdot f_1)\cdot f_2)(e)
=\xi(n_1(m_1(e)))f_1(m_0(r_E(e)))f_2(r_E(e)).
\]
By nondegeneracy of $\mu_0$ and continuity, we get $\pi^1=\overline{\mu_1}\circ\nu^1$, so we are done.
\end{proof}

\begin{theorem}\label{topfunctor}
The assignments
\begin{align*}
{\rm ob}({\bf TGraph})\ni E&\longmapsto \mathcal{T}C^*(E)\in{\rm ob}({\bf MC}^*_\mathbb{T}),\\
{\rm hom}({\bf TGraph})\ni (m_0,m_1)&\longmapsto \mathcal{T}_{\bar{\mu}^1,\bar{\mu}^0}\in{\rm hom}({\bf MC}^*_{\mathbb{T}}),
\end{align*}
where $\bar{\mu_1}=\overline{t^1_E}\circ\mu_1$ and $\bar{\mu_0}=\overline{t^0_E}\circ\mu_0$, give rise to a contravariant functor from the category of topological graphs and factor maps to the category of $\mathbb{T}$-$C^*$-algebras and nondegenerate $\mathbb{T}$-ho\-mo\-mor\-phisms. Furthermore, $\mathcal{T}_{\bar{\mu_1},\bar{\mu_0}}$ is nondegenerate, and is injective whenever $\mu_0$ is.
\end{theorem}
\begin{proof}
The desired functor is a composition of the contravariant functor from \Cref{funtpcorr} with the covariant functor from \Cref{toefunct}.
\end{proof}

Note that in the case of topological graph correspondences, we have that $M_{A_E}(\mathcal{T}C^*(E))=M(\mathcal{T}C^*(E))$ and $M_{A_E}(C^*(E))=M(C^*(E))$ because $t^0_E(A_E)\subseteq \mathcal{T}C^*(E)$ and $c^0_E(A_E)\subseteq C^*(E)$. Next, we prove an analogous functoriality of the topological graph $C^*$-algebra construction using the regularity condition.

\begin{lemma}\label{reglem}
Let $m:E\to F$ be a regular factor map between topological graphs. Then the TP correspondence morphism $(\mu_1,\mu_0):(X_F,A_F)\to (M_{A_E}(X_E),M(A_E))$ from \Cref{corhom} is a CP correspondence morphism.
\end{lemma}
\begin{proof}
We need to prove the conditions (C2) and (C3) of \Cref{cpmor}. To prove (C2), recall that $J_{X_F}=C_0(F^0_{\rm reg})$, where $F^0_{\rm reg}$ is the subset of regular vertices. One has to show that for every $f\in C_0(E^0)$ and $g\in C_0(F^0_{\rm reg})$, it follows that $\mu_0(g)f\in C_0(E^0_{\rm reg})$. Note that, since $m_0$ satisfies the regularity condition, if $v\in E^0_{\rm sg}$, then
\[
(\mu_0(g)f)(v)=g(m_0(v))f(v)=0.
\]
Since $\mu_0(g)$ is bounded and $f$ vanishes at infinity, we have that $\mu_0(g)f\in C_0(E^0)$. As this function vanishes outside $E^0_{\rm reg}$, we conclude that $\mu_0(g)f\in C_0(E^0_{\rm reg})$. The operator identity in condition (C3) holds for any factor map $m:E\to F$ and follows by the same argument as in~\cite[proof of Theorem~5.6, Step~3]{dkq} (the proof of the commutativity of the outer square), using~\Cref{rangebijectivity}.
\end{proof}

\begin{lemma}\label{funtpcorrcp}
The assignments
\begin{align*}
{\rm ob}({\bf TGraph_{\rm reg}})\ni E&\longmapsto (X_E,A_E)\in{\rm ob}({\bf Corr^*}_{\rm CP}),\\
{\rm hom}({\bf TGraph_{\rm reg}})\ni (m_0,m_1)&\longmapsto(\mu_1,\mu_0)\in{\rm hom}({\bf Corr^*}_{\rm CP}),
\end{align*}
give rise to a contravariant functor from the category of topological graphs and regular factor maps to the category of nondegenerate correspondences and CP correspondence morphisms.
\end{lemma}
\begin{proof}
The assignments are well defined by \Cref{reglem}. The rest of the proof is as in \Cref{funtpcorr}.
\end{proof}

\begin{theorem}\label{main}
The assignments
\begin{align*}
{\rm ob}({\bf TGraph}_{\rm reg})\ni E&\longmapsto C^*(E)\in{\rm ob}({\bf MC}^*_\mathbb{T}),\\
{\rm hom}({\bf TGraph}_{\rm reg})\ni (m_0,m_1)&\longmapsto \mathcal{O}_{\bar{\mu}^1,\bar{\mu}^0}\in{\rm hom}({\bf MC}^*_{\mathbb{T}}),
\end{align*}
where $\bar{\mu_1}=\overline{c^1_E}\circ\mu_1$ and $\bar{\mu_0}=\overline{c^0_E}\circ\mu_0$, give rise to a contravariant functor from the category of topological graphs and regular factor maps to the category of $\mathbb{T}$-$C^*$-algebras and nondegenerate $\mathbb{T}$-ho\-mo\-mor\-phisms. Furthermore, $\mathcal{O}_{\bar{\mu_1},\bar{\mu_0}}$ is nondegenerate, and is injective whenever $\mu_0$ is.
\end{theorem}
\begin{proof}
The desired functor is a composition of the contravariant functor from \Cref{funtpcorrcp} with the covariant functor from \Cref{cuntzfunct}.
\end{proof}

We conclude with an application of~\Cref{main} to crossed products by the gauge action. 
The following example shows that the canonical embedding of a topological graph $C^*$-algebra into the multiplier
algebra of its crossed product by the gauge action is induced by the projection from a~skew-product topological graph. 
This projection is a nonproper regular factor map whenever the vertex space is nonempty.

\begin{example}
Let $F$ be a topological graph with $F^0\neq\emptyset$. We define a
topological graph $E$ by
\[
E^0:=F^0\times\mathbb{Z},\qquad
E^1:=F^1\times\mathbb{Z},
\]
with the product topologies and with range and source maps
\[
r_E(e,n):=(r_F(e),n),\qquad
s_E(e,n):=(s_F(e),n-1).
\]
Since $r_F$ is a local homeomorphism, so is $r_E$. The graph $E$ is
the skew-product topological graph associated to the constant
labeling map $F^1\to\mathbb{Z}$ taking value
$1$ for all edges~(c.f.~\cite[Section~2]{kqskewproducts}; note that we use a different source-range convention).

Let $m:E\to F$ consist of the coordinate projections
\[
m_0(v,n):=v,\qquad m_1(e,n):=e.
\]
Clearly, $m$ is a topological graph homomorphism. The maps
$\theta_r$ and $\theta_s$ are homeomorphisms, with inverses given by
\[
(x,(r_F(x),n))\longmapsto (x,n),\qquad
(x,(s_F(x),n))\longmapsto (x,n+1),
\]
respectively. Thus, $m$ is a factor map. Furthermore, for every
neighborhood $U$ of $v\in F^0$ and every $n\in\mathbb{Z}$, we have
\[
s_E^{-1}(U\times\{n\})=s_F^{-1}(U)\times\{n+1\}.
\]
It follows that $E^0_{\rm fin}=F^0_{\rm fin}\times\mathbb{Z}$.
Since $s_E(E^1)=s_F(F^1)\times\mathbb{Z}$, we also have
$E^0_{\rm sink}=F^0_{\rm sink}\times\mathbb{Z}$. Hence,
\[
E^0_{\rm reg}=F^0_{\rm reg}\times\mathbb{Z}.
\]
Consequently, $m$ is regular. It is nonproper, since
$m_0^{-1}(\{v\})=\{v\}\times\mathbb{Z}$ for every $v\in F^0$. By~\Cref{main}, the regular factor map $m$ induces a nondegenerate
gauge-equivariant $*$-homomorphism
\[
\mu:C^*(F)\longrightarrow M(C^*(E)).
\]
It is injective because $m_0$ is surjective.

Finally, let $\gamma$ denote the gauge action on $C^*(F)$ and recall 
that $C^*(E)$ is isomorphic with $C^*(F)\rtimes_\gamma\mathbb{T}$ (see~\cite[Remark~5.11]{dkq}
and~\cite[Theorem~3.1 and Proposition~4.2]{kqskewproducts}). Under this isomorphism, $\mu$ corresponds to the canonical nondegenerate $*$-homomorphism
\[
i_{C^*(F)}:C^*(F)\longrightarrow
M(C^*(F)\rtimes_\gamma\mathbb{T}).
\]
Thus, $i_{C^*(F)}$ is induced by a nonproper regular factor map whenever
$F^0\neq\emptyset$.
\end{example}


\bibliographystyle{plain}
\bibliography{join}

@article{kqskewproducts,
  author  = {Kaliszewski, S. and Quigg, John},
  title   = {Coactions and skew products of topological graphs},
  journal = {Integral Equations Operator Theory},
  year    = {2013},
  volume  = {75},
  number  = {2},
  pages   = {187--196},
  doi     = {10.1007/s00020-012-2022-4}
}

@article{hrt20,
  author  = {Hajac, Piotr M. and Reznikoff, Sarah and Tobolski, Mariusz},
  title   = {Pullbacks of graph {$C^*$}-algebras from admissible pushouts of graphs},
  journal = {Banach Center Publ.},
  year    = {2020},
  volume  = {120},
  pages   = {169--178},
  doi     = {10.4064/bc120-13}
}

@article{hongszymanski,
  author  = {Hong, Jeong Hee and Szyma{\'n}ski, Wojciech},
  title   = {Quantum spheres and projective spaces as graph algebras},
  journal = {Comm. Math. Phys.},
  year    = {2002},
  volume  = {232},
  number  = {1},
  pages   = {157--188},
  doi     = {10.1007/s00220-002-0732-1}
}

@article{hongszymanskiballs,
  author  = {Hong, Jeong Hee and Szyma{\'n}ski, Wojciech},
  title   = {Noncommutative balls and mirror quantum spheres},
  journal = {J. Lond. Math. Soc. (2)},
  year    = {2008},
  volume  = {77},
  number  = {3},
  pages   = {607--626},
  doi     = {10.1112/jlms/jdn003}
}

@article{brzezinskiszymanski,
  author  = {Brzezi{\'n}ski, Tomasz and Szyma{\'n}ski, Wojciech},
  title   = {The {$C^*$}-algebras of quantum lens and weighted projective spaces},
  journal = {J. Noncommut. Geom.},
  year    = {2018},
  volume  = {12},
  number  = {1},
  pages   = {195--215},
  doi     = {10.4171/JNCG/274}
}

@article{neshveyevtuset2012,
  author  = {Neshveyev, Sergey and Tuset, Lars},
  title   = {Quantized Algebras of Functions on Homogeneous Spaces
             with Poisson Stabilizers},
  journal = {Comm. Math. Phys.},
  volume  = {312},
  number  = {1},
  pages   = {223--250},
  year    = {2012},
  doi     = {10.1007/s00220-012-1455-6}
}

@article{tobolskiquivers,
  author  = {Tobolski, Mariusz},
  title   = {On morphisms of topological quivers},
  journal = {Proc. Amer. Math. Soc.},
  year    = {2026},
  doi     = {10.1090/proc/17979},
  note    = {In press}
}

@article{gqtgluing,
  author  = {Gothe, Atul and Quigg, John and Tobolski, Mariusz},
  title   = {Gluing topological graph {$C^*$}-algebras},
  journal = {J. Topol. Anal.},
  year    = {2026},
  doi     = {10.1142/S1793525326500196},
  note    = {Online ready}
}

@article{th-24,
  author  = {Hajac, Piotr M. and Tobolski, Mariusz},
  title   = {From length-preserving pushouts of graphs to
             one-surjective pullbacks of graph algebras},
  journal = {J. Noncommut. Geom.},
  year    = {2026},
  volume  = {20},
  number  = {2},
  pages   = {607--655},
  doi     = {10.4171/JNCG/612}
}

@book{joyofcats,
    AUTHOR = {Ad\'{a}mek, Ji\v{r}\'{\i} and Herrlich, Horst and
              Strecker, George E.},
     TITLE = {Abstract and concrete categories: the joy of cats},
   JOURNAL = {Repr. Theory Appl. Categ.},
 PUBLISHER = {Wiley, New York},
      YEAR = {2006},
     PAGES = {1--507},
   MRCLASS = {18-02 (08C05 18A20 18B30 54B30)},
  MRNUMBER = {2240597},
}

@article {katsura01,
    AUTHOR = {Katsura, Takeshi},
     TITLE = {Ideal structure of {$C^*$}-algebras associated with
              {$C^*$}-correspondences},
   JOURNAL = {Pacific J. Math.},
    VOLUME = {230},
      YEAR = {2007},
    NUMBER = {1},
     PAGES = {107--145},
      ISSN = {0030-8730},
   MRCLASS = {46L05 (46L55)},
  MRNUMBER = {2413377},
MRREVIEWER = {Mark Tomforde},
       DOI = {10.2140/pjm.2007.230.107},
       URL = {https://doi.org/10.2140/pjm.2007.230.107},
}

@incollection {gelfandnaimark,
    AUTHOR = {Gelffand, I. and Naimark, M.},
     TITLE = {On the imbedding of normed rings into the ring of operators in
              {H}ilbert space},
 BOOKTITLE = {{$C^\ast$}-algebras: 1943--1993 ({S}an {A}ntonio, {TX}, 1993)},
    SERIES = {Contemp. Math.},
    VOLUME = {167},
     PAGES = {2--19},
      NOTE = {Corrected reprint of the 1943 original [MR {{\bf{5}}}, 147]},
 PUBLISHER = {Amer. Math. Soc., Providence, RI},
      YEAR = {1994},
   MRCLASS = {46L05 (01A75)},
  MRNUMBER = {1292007},
       DOI = {10.1090/conm/167/1292007},
       URL = {https://doi.org/10.1090/conm/167/1292007},
}

@book {williams,
    AUTHOR = {Williams, Dana P.},
     TITLE = {Crossed products of {$C{^\ast}$}-algebras},
    SERIES = {Mathematical Surveys and Monographs},
    VOLUME = {134},
 PUBLISHER = {American Mathematical Society, Providence, RI},
      YEAR = {2007},
     PAGES = {xvi+528},
      ISBN = {978-0-8218-4242-3; 0-8218-4242-0},
   MRCLASS = {46-02 (22D25 46L05 46L35 46L55 46L85)},
  MRNUMBER = {2288954},
MRREVIEWER = {Jonathan M. Rosenberg},
       DOI = {10.1090/surv/134},
       URL = {https://doi.org/10.1090/surv/134},
}

@article {dkr66,
    AUTHOR = {Doplicher, Sergio and Kastler, Daniel and Robinson, Derek W.},
     TITLE = {Covariance algebras in field theory and statistical mechanics},
   JOURNAL = {Comm. Math. Phys.},
    VOLUME = {3},
      YEAR = {1966},
     PAGES = {1--28},
      ISSN = {0010-3616},
   MRCLASS = {46.65 (81.46)},
  MRNUMBER = {205095},
MRREVIEWER = {D. Ruelle},
       URL = {http://projecteuclid.org/euclid.cmp/1103839349},
}

@incollection {pimsner,
    AUTHOR = {Pimsner, Michael V.},
     TITLE = {A class of {$C^*$}-algebras generalizing both
              {C}untz-{K}rieger algebras and crossed products by {${\mathbb
              Z}$}},
 BOOKTITLE = {Free probability theory ({W}aterloo, {ON}, 1995)},
    SERIES = {Fields Inst. Commun.},
    VOLUME = {12},
     PAGES = {189--212},
 PUBLISHER = {Amer. Math. Soc., Providence, RI},
      YEAR = {1997},
   MRCLASS = {46L05 (46L55 46L80)},
  MRNUMBER = {1426840},
MRREVIEWER = {Michael Frank},
}

@article {fr99,
    AUTHOR = {Fowler, Neal J. and Raeburn, Iain},
     TITLE = {The {T}oeplitz algebra of a {H}ilbert bimodule},
   JOURNAL = {Indiana Univ. Math. J.},
    VOLUME = {48},
      YEAR = {1999},
    NUMBER = {1},
     PAGES = {155--181},
      ISSN = {0022-2518},
   MRCLASS = {46L08 (46L45 47L55 47L65)},
  MRNUMBER = {1722197},
MRREVIEWER = {Michael Frank},
       DOI = {10.1512/iumj.1999.48.1639},
       URL = {https://doi.org/10.1512/iumj.1999.48.1639},
}

@article {katsura0,
    AUTHOR = {Katsura, Takeshi},
     TITLE = {On {$C^*$}-algebras associated with {$C^*$}-correspondences},
   JOURNAL = {J. Funct. Anal.},
    VOLUME = {217},
      YEAR = {2004},
    NUMBER = {2},
     PAGES = {366--401},
      ISSN = {0022-1236},
   MRCLASS = {46L05 (46L55)},
  MRNUMBER = {2102572},
MRREVIEWER = {Mark Tomforde},
       DOI = {10.1016/j.jfa.2004.03.010},
       URL = {https://doi.org/10.1016/j.jfa.2004.03.010},
}

@article {exel,
    AUTHOR = {Exel, Ruy},
     TITLE = {Circle actions on {$C^*$}-algebras, partial automorphisms,
              and a generalized {P}imsner-{V}oiculescu exact sequence},
   JOURNAL = {J. Funct. Anal.},
    VOLUME = {122},
      YEAR = {1994},
    NUMBER = {2},
     PAGES = {361--401},
      ISSN = {0022-1236},
   MRCLASS = {46L55 (46L80 47B35)},
  MRNUMBER = {1276163},
MRREVIEWER = {Hiroshi Takai},
       DOI = {10.1006/jfan.1994.1073},
       URL = {https://doi.org/10.1006/jfan.1994.1073},
}

@inproceedings {woronowicz1,
    AUTHOR = {Woronowicz, S. L.},
     TITLE = {Pseudospaces, pseudogroups and {P}ontriagin duality},
 BOOKTITLE = {Mathematical problems in theoretical physics ({P}roc.
              {I}nternat. {C}onf. {M}ath. {P}hys., {L}ausanne, 1979)},
    SERIES = {Lecture Notes in Phys.},
    VOLUME = {116},
     PAGES = {407--412},
 PUBLISHER = {Springer, Berlin-New York},
      YEAR = {1980},
   MRCLASS = {46L05 (22D25 46M99)},
  MRNUMBER = {582650},
MRREVIEWER = {\`E. V. Kissin},
}

@article {woronowicz2,
    AUTHOR = {Woronowicz, S. L.},
     TITLE = {From multiplicative unitaries to quantum groups},
   JOURNAL = {Internat. J. Math.},
    VOLUME = {7},
      YEAR = {1996},
    NUMBER = {1},
     PAGES = {127--149},
      ISSN = {0129-167X},
   MRCLASS = {46L89 (16W30 81R50)},
  MRNUMBER = {1369908},
MRREVIEWER = {Aldo J. Lazar},
       DOI = {10.1142/S0129167X96000086},
       URL = {https://doi.org/10.1142/S0129167X96000086},
}

@article {dkq,
    AUTHOR = {Deaconu, Valentin and Kumjian, Alex and Quigg, John},
     TITLE = {Group actions on topological graphs},
   JOURNAL = {Ergodic Theory Dynam. Systems},
    VOLUME = {32},
      YEAR = {2012},
    NUMBER = {5},
     PAGES = {1527--1566},
      ISSN = {0143-3857},
   MRCLASS = {37A55 (05C90 22D40 46L55)},
  MRNUMBER = {2974209},
MRREVIEWER = {Claire Anantharaman-Delaroche},
       DOI = {10.1017/S014338571100040X},
       URL = {https://doi.org/10.1017/S014338571100040X},
}

@article {enchilada,
    AUTHOR = {Echterhoff, Siegfried and Kaliszewski, S. and Quigg, John and
              Raeburn, Iain},
     TITLE = {A categorical approach to imprimitivity theorems for
              {$C^*$}-dynamical systems},
   JOURNAL = {Mem. Amer. Math. Soc.},
    VOLUME = {180},
      YEAR = {2006},
    NUMBER = {850},
     PAGES = {viii+169},
      ISSN = {0065-9266},
   MRCLASS = {46L55 (18A99 46L05 46L08 46M15)},
  MRNUMBER = {2203930},
MRREVIEWER = {Judith A. Packer},
       DOI = {10.1090/memo/0850},
       URL = {https://doi.org/10.1090/memo/0850},
}

@article {katsura1,
    AUTHOR = {Katsura, Takeshi},
     TITLE = {A class of {$C^\ast$}-algebras generalizing both graph
              algebras and homeomorphism {$C^\ast$}-algebras. {I}.
              {F}undamental results},
   JOURNAL = {Trans. Amer. Math. Soc.},
    VOLUME = {356},
      YEAR = {2004},
    NUMBER = {11},
     PAGES = {4287--4322},
      ISSN = {0002-9947},
   MRCLASS = {46L05 (37B99 46L55 46L80)},
  MRNUMBER = {2067120},
MRREVIEWER = {Valentin Deaconu},
       DOI = {10.1090/S0002-9947-04-03636-0},
       URL = {https://doi.org/10.1090/S0002-9947-04-03636-0},
}

@article {katsura2,
    AUTHOR = {Katsura, Takeshi},
     TITLE = {A class of {$C^*$}-algebras generalizing both graph algebras
              and homeomorphism {$C^*$}-algebras. {II}. {E}xamples},
   JOURNAL = {Internat. J. Math.},
    VOLUME = {17},
      YEAR = {2006},
    NUMBER = {7},
     PAGES = {791--833},
      ISSN = {0129-167X},
   MRCLASS = {46L05 (37B99 46L55)},
  MRNUMBER = {2253144},
MRREVIEWER = {Valentin Deaconu},
       DOI = {10.1142/S0129167X06003722},
       URL = {https://doi.org/10.1142/S0129167X06003722},
}

@article {katsura3,
    AUTHOR = {Katsura, Takeshi},
     TITLE = {A class of {$C^*$}-algebras generalizing both graph algebras
              and homeomorphism {$C^*$}-algebras. {III}. {I}deal structures},
   JOURNAL = {Ergodic Theory Dynam. Systems},
    VOLUME = {26},
      YEAR = {2006},
    NUMBER = {6},
     PAGES = {1805--1854},
      ISSN = {0143-3857},
   MRCLASS = {46L05 (37B99 46L55)},
  MRNUMBER = {2279267},
MRREVIEWER = {Valentin Deaconu},
       DOI = {10.1017/S0143385706000320},
       URL = {https://doi.org/10.1017/S0143385706000320},
}

@article {kqr,
    AUTHOR = {Kaliszewski, S. and Quigg, John and Robertson, David},
     TITLE = {Functoriality of {C}untz-{P}imsner correspondence maps},
   JOURNAL = {J. Math. Anal. Appl.},
    VOLUME = {405},
      YEAR = {2013},
    NUMBER = {1},
     PAGES = {1--11},
      ISSN = {0022-247X},
   MRCLASS = {47L20 (47L45)},
  MRNUMBER = {3053482},
       DOI = {10.1016/j.jmaa.2013.02.069},
       URL = {https://doi.org/10.1016/j.jmaa.2013.02.069},
}

\Addresses

\end{document}